\documentclass[11pt,a4paper]{amsart}
\usepackage[T1]{fontenc}
\usepackage[utf8]{inputenc}
\usepackage{lmodern,microtype}
\usepackage{amssymb,mathtools}
\usepackage[margin=3cm]{geometry}
\usepackage[hidelinks]{hyperref}

\newtheorem{theorem}{Theorem}[section]
\newtheorem{lemma}[theorem]{Lemma}
\newtheorem{proposition}[theorem]{Proposition}
\newtheorem{mainthm}{Theorem}

\theoremstyle{definition}
\newtheorem{definition}[theorem]{Definition}
\theoremstyle{remark}
\newtheorem{remark}[theorem]{Remark}
\numberwithin{equation}{section}

\newcommand{\R}{\mathbb{R}}
\newcommand{\C}{\mathbb{C}}
\newcommand{\Z}{\mathbb{Z}}
\newcommand{\N}{\mathbb{N}}
\newcommand{\id}{\mathrm{id}}
\DeclareMathOperator{\im}{Im}
\DeclareMathOperator{\re}{Re}
\newcommand{\abs}[1]{\lvert #1\rvert}

\newcommand{\ca}{c_{\mathrm A}}
\newcommand{\cs}{c_{\ast}}
\newcommand{\Cs}{C_{\ast}}
\newcommand{\eA}{\varepsilon_{\mathrm A}}

\title[$C^n$ invariant Lagrangian tori]{Invariant Lagrangian tori of class $C^n$ in nearly integrable Hamiltonian systems with $C^{2n}$ perturbations satisfying a Dini condition}
\author{Joachim Paulusch}
\address{Hünstetten (Beuerbach), Germany}
\email{alm@alm-paulusch.de}
\thanks{Earlier publications of the author appeared under the name Joachim Albrecht.}
\date{December 10, 2026}

\begin{document}

\begin{abstract}
We consider a Hamiltonian system with $n\ge2$ degrees of freedom which is a small perturbation of an analytic, integrable and non-degenerate system, with a frequency vector satisfying a Diophantine condition with the smallest possible exponent $n-1$. The perturbation is of class $C^{2n}$, and the moduli of continuity of its pure derivatives of order $2n$ satisfy a Dini condition. In an earlier paper we showed that the system has an invariant torus which is a $C^1$ Lagrangian graph, with a $C^1$ parametrization conjugating the flow to the linear one. Here we show that the torus is the graph of the gradient of a function of class $C^{n+1}$, so it is a Lagrangian graph of class $C^n$. Moreover, we give an explicit modulus of continuity for the derivatives of order $n$ of the graph and for the first derivatives of the parametrization, in terms of the moduli of continuity of the derivatives of order $2n$.
For H\"older continuous derivatives this reproduces, in the critical case, the relation between the regularity of the graph and of the parametrization known from Salamon's theorem for larger Diophantine exponents. We also explain why the parametrization cannot be expected to be more regular than $C^1$.
\end{abstract}

\maketitle

\tableofcontents

\section{Introduction}

\subsection{The problem}
We consider Hamiltonian systems
\begin{equation}\label{eq:hamsys}
  \dot x=H_y(x,y),\qquad\dot y=-H_x(x,y),
\end{equation}
with $n\ge2$ degrees of freedom, angular variables $x\in\R^n$ (that is, $H$ is $2\pi$-periodic in $x_1,\dots,x_n$) and action variables $y\in\R^n$. We assume that $H$ is a small perturbation of an analytic integrable Hamiltonian and write it in the form
\begin{equation}\label{eq:H}
  H(x,y)=a+\langle\omega,y\rangle+\tfrac12\langle y,Cy\rangle+h(x,y),
\end{equation}
with $a\in\R$, a frequency vector $\omega\in\R^n$, a real symmetric invertible matrix $C$ (Kolmogorov's non-degeneracy condition), and a small perturbation $h$; here $\langle x,y\rangle=\sum_jx_jy_j$. If $h=0$, the torus $\{y=0\}$ is invariant, and the flow on it is $x(t)=x_0+\omega t$. We assume that $\omega$ satisfies the Diophantine condition
\begin{equation}\label{eq:dioph}
  \abs{\langle k,\omega\rangle}\ge\frac{\gamma}{\abs k^{\tau}}\qquad\text{for all }k\in\Z^n\setminus\{0\},
\end{equation}
with $\gamma>0$ and the smallest possible exponent $\tau=n-1$; here $\abs k=\max_j\abs{k_j}$. These $\omega$ form a set of measure zero, which nevertheless has the cardinality of the continuum in every open set \cite{Russmann75}.

The perturbation $h\colon\R^{2n}\to\R$ is assumed to be $2\pi$-periodic in all $2n$ variables and of class $C^{2n}$, and the moduli of continuity $K_j$ of the pure derivatives $\partial^{2n}h/\partial z_j^{2n}$, $j=1,\dots,2n$, are assumed to satisfy the Dini condition
\begin{equation}\label{eq:dini}
  \int_0^1\frac{K_j(\delta)}{\delta}\,d\delta<\infty .
\end{equation}
Here the modulus of continuity of a continuous periodic function $g$ is $K_g(\delta)=\sup\{\abs{g(z)-g(z')}:\abs{z-z'}\le\delta\}$. Every H\"older condition implies \eqref{eq:dini}, but not conversely; a modulus of continuity behaving like $(\log1/\delta)^{-a}$ with $a>1$ is an example. The periodicity of $h$ in $y$ is a technical assumption, which can be removed by a cut-off \cite[Lemma~1.6]{Poschel80}.

\subsection{Background}
For the history of the problem how many derivatives are needed for the persistence of invariant tori we refer to \cite{P1} and the references there. We only recall that Moser \cite{Moser70} suggested to approximate $h$ by analytic functions and to apply an analytic KAM theorem to one correction at a time, that P\"oschel \cite{Poschel80} carried this out for $h\in C^\ell$, $\ell>2n$, and Salamon \cite{Salamon04} for $\ell>2\tau+2>2n$, and that Cheng and Wang \cite{ChengWang13} showed that perturbations which are small in $C^{2n-\varepsilon}$ can destroy a torus. For $\tau=n-1$, the author showed in \cite{AlbrechtDiss,Albrecht07} that the Dini condition \eqref{eq:dini} suffices, but obtained the torus only as a continuous manifold. In \cite{P1} we showed that the torus is a $C^1$ Lagrangian graph with a $C^1$ parametrization. The present paper shows that the torus is much more regular than that.

\subsection{Result}
Put
\begin{equation}\label{eq:K}
  K(t):=K_1(t)+\dots+K_{2n}(t)+t,\qquad\Lambda(d):=\int_0^d\frac{K(t)}{t}\,dt+d\int_d^1\frac{K(t)}{t^2}\,dt\qquad(0<d\le1).
\end{equation}
By \eqref{eq:dini}, $\Lambda(d)\to0$ as $d\to0$: the first integral tends to zero, and the second term equals $\int_d^1(d/t)\,K(t)\,t^{-1}\,dt$, which tends to zero by dominated convergence.

\begin{mainthm}\label{thm:main}
Let $n\ge2$, let $H$ be given by \eqref{eq:H} with $a\in\R$, a real symmetric invertible matrix $C$, and $\omega$ satisfying \eqref{eq:dioph} with $\tau=n-1$. Let $h\colon\R^{2n}\to\R$ be $2\pi$-periodic in all variables and of class $C^{2n}$, and suppose that the moduli of continuity $K_j$ of $\partial^{2n}h/\partial z_j^{2n}$, $j=1,\dots,2n$, satisfy \eqref{eq:dini}. Then there is a constant $\eA>0$, depending only on $n$, $\gamma$, $C$ and $K$, such that the following holds if $\sup_{\R^{2n}}\abs h\le\eA$. There are continuously differentiable maps $X,Y\colon\R^n\to\R^n$ such that $X-\id$ and $Y$ are $2\pi$-periodic, $X$ is a $C^1$ diffeomorphism of $\R^n$, and:
\begin{enumerate}
\item For every $\xi_0\in\R^n$ the function $t\mapsto\bigl(X(\xi_0+\omega t),Y(\xi_0+\omega t)\bigr)$ is a solution of \eqref{eq:hamsys}. It is of class $C^{2n}$ in $t$, and the derivatives $\partial_\omega^j(X,Y)(\xi):=\frac{d^j}{dt^j}\big|_{t=0}(X,Y)(\xi+\omega t)$ along $\omega$ exist and are continuous on $\R^n$ for $j\le2n$.
\item There is a function $\Phi\in C^{n+1}(\R^n)$ with $2\pi$-periodic gradient such that $\nabla\Phi=Y\circ X^{-1}$ and $H(x,\nabla\Phi(x))$ is constant. The torus $\{(x,\nabla\Phi(x)):x\in\R^n\}$ is invariant under \eqref{eq:hamsys}, every orbit on it is dense in it, and it is a Lagrangian submanifold of class $C^n$.
\item There is a constant $c$, depending only on $n$, $\gamma$, $C$ and $K$, such that
\begin{align*}
  \abs{X_\xi(\xi)-X_\xi(\xi')}+\abs{Y_\xi(\xi)-Y_\xi(\xi')}&\le c\,\Lambda(\abs{\xi-\xi'})&&\text{for }0<\abs{\xi-\xi'}\le1,\\
  \abs{\partial^\alpha\Phi(x)-\partial^\alpha\Phi(x')}&\le c\,\Lambda(\abs{x-x'})&&\text{for }0<\abs{x-x'}\le1,\ \abs\alpha=n+1.
\end{align*}
\end{enumerate}
\end{mainthm}

Here $X_\xi$ and $Y_\xi$ are the Jacobian matrices, $\abs\cdot$ is the operator norm belonging to the maximum norm, and $\partial^\alpha$ is a partial derivative of order $\abs\alpha$.

\emph{Relation to \cite{P1}.} The existence of $X$, $Y$ and $\Phi$, the first statement of (1), and (2) with $\Phi\in C^2$ and a torus of class $C^1$ are \cite[Theorem~A]{P1}. New are: $\Phi\in C^{n+1}$ and the torus of class $C^n$ in (2), the smoothness along the orbits in (1), and the moduli of continuity in (3). The maps are constructed as in \cite{P1}, with a slightly modified iteration (Section~\ref{sec:iteration}).

\subsection{Discussion}
The graph of the torus is considerably more regular than its parametrization $(X,Y)$: it has $n$ derivatives instead of one. If $K_j(\delta)\le L\delta^\alpha$ with $0<\alpha<1$, that is, if $h\in C^{2n+\alpha}$, then $\Lambda(d)\le c'd^\alpha$, so $X,Y\in C^{1+\alpha}$ and $\nabla\Phi\in C^{n+\alpha}$. If the $K_j$ behave like $(\log1/\delta)^{-a}$ with $a>1$, then $\Lambda(d)$ is of order $(\log1/d)^{1-a}$. The summand $t$ in $K$ contributes only $d(1+\log(1/d))$ to $\Lambda(d)$.

The same difference between parametrization and graph occurs in Salamon's theorem \cite[Theorem~2]{Salamon04}. There, for $\tau>n-1$, $m>0$ and $H\in C^\ell$ with $\ell>2\tau+2+m$, Salamon obtains a parametrization $u\in C^s$ and a graph $v\circ u^{-1}\in C^{s+\tau}$ for every $s\le m+1$ with $s\notin\N$ and $s+\tau\notin\N$; see also \cite{Bounemoura20}. Theorem~\ref{thm:main} corresponds to the limiting case $m=0$, $s=1$, $\tau=n-1$, which is not covered there: the parametrization is of class $C^1$ and the graph of class $C^{\tau+1}=C^n$. In the H\"older case, $X,Y\in C^{1+\alpha}$ and $\nabla\Phi\in C^{n+\alpha}$ is what \cite[Theorem~2]{Salamon04} with $s=1+\alpha$ would formally give for $\tau=n-1$ and $\ell$ slightly larger than $2n+\alpha$. For results in terms of general moduli of continuity for $\tau>n-1$ see \cite{TongLi25}.

Can the parametrization be more regular than $C^1$? Since the torus is fixed, one might hope to obtain the regularity of $X$ a posteriori from that of $\Phi$. In Section~\ref{sec:balance} we explain, heuristically, why this does not lead beyond $C^1$: $X$ is the linearizing conjugacy of the vector field $x\mapsto H_y(x,\nabla\Phi(x))$ on the torus, which is of class $C^n$, and the small divisors cost $\tau=n-1$ derivatives. The only additional smoothness we can establish is the one along the orbits stated in (1).

\subsection{Idea of the proof}
The proof of \cite{P1} follows Moser's method \cite{Moser70}, as suggested by R\"ussmann: $h$ is approximated by analytic functions $h_k$ on complex strips of width $\delta_k\to0$, and an analytic KAM theorem is applied to one correction $h_{k+1}-h_k$ at a time. The resulting simple canonical transformations $Z_k$ are composed and converge in $C^1$ on the torus. We add two observations.

First, the graph of the torus changes in step $k$ only through the component of the transformation in the direction of the action variables; a mere reparametrization of the torus does not change the graph. In the analytic KAM theorem this component is of order $\vartheta s$, where $\vartheta=\abs R/s^2$ is the relative size of the perturbation $R$ and $s$ the width of the domain in the action variables (Theorem~\ref{thm:analytic}, estimate \eqref{eq:wsmall}). The corresponding estimate $\abs{v\circ u^{-1}}\le c\delta r^{\tau+1}$ for the graph appears in \cite[Theorem~1]{Salamon04}. In step $k$ we have $s_k=\delta_k^n$ and $\vartheta_k\approx K(\delta_k)$, so the graph changes by $O(K(\delta_k)\,\delta_k^n)$ on a complex strip of width proportional to $\delta_k$. Cauchy's estimate for the derivatives of order $n$ leaves terms of order $K(\delta_k)$, and these are summable by \eqref{eq:dini}.

Second, since the correction of step $k$ lives on the scale $\delta_k$, a difference over a distance $d$ can be estimated directly for the steps with $\delta_k\le d$, and by the mean value theorem for those with $\delta_k>d$. This gives the modulus of continuity $\Lambda$, provided $\vartheta_k\le c\,K(\delta_k)$. For this we organize the iteration slightly differently from \cite{P1}, following a suggestion of Jonas Mahnkopp: the terms of order three and higher in the action variables are kept in the normal form instead of being treated as part of the next perturbation. Then $\vartheta_{k+1}$ measures only the correction $h_{k+1}-h_k$.

\subsection{Organization}
Section~\ref{sec:tools} contains the notation and auxiliary results, among them a lemma on inverse maps on complex strips. Section~\ref{sec:analytic} states a variant of the analytic KAM theorem of \cite{P1} for general normal forms, together with the new estimate for the graph, and proves what is new. Section~\ref{sec:iteration} describes the modified iteration. Theorem~\ref{thm:main} is proved in Section~\ref{sec:proof}. Section~\ref{sec:balance} discusses the regularity of the parametrization. We give complete statements throughout and indicate after each of them what is new compared with \cite{P1}; proofs of statements which are taken over unchanged are only recalled.

\section{Notation and auxiliary results}\label{sec:tools}

\subsection{Norms and domains}
For $z\in\C^m$ we use the maximum norm $\abs z=\max_j\abs{z_j}$, and for a matrix $A\in\C^{m\times l}$ the corresponding operator norm $\abs A=\max_i\sum_j\abs{a_{ij}}$. Then $\abs{Az}\le\abs A\abs z$, $\abs{AB}\le\abs A\abs B$, and $\abs{A^T}\le m\abs A$ for $A\in\C^{m\times l}$. The identity matrix is $E$. If $\abs{A-E}\le\frac12$, then $A$ is invertible and $\abs{A^{-1}}\le2$ (Neumann series). We write $A^{-T}:=(A^{-1})^T$ for invertible $A$.

For $r,s>0$ we define the convex complex domains
\[
  S(r)=\{x\in\C^n:\abs{\im x}<r\},\qquad D(r,s)=\{(x,y)\in\C^{2n}:\abs{\im x}<r,\ \abs y<s\},
\]
and $S'(\rho)=\{z\in\C^{2n}:\abs{\im z}<\rho\}$. We denote by $P(r,s)$ the space of bounded analytic functions $F\colon D(r,s)\to\C$ which are $2\pi$-periodic in $x_1,\dots,x_n$ and real for real arguments, and by $P(r)$ the corresponding space of functions on $S(r)$; vector and matrix valued functions of this kind form the spaces $P_m(r,s)$, $P_m(r)$ and $P_{n\times n}(r)$. The supremum of $\abs F$ over a set $M$ is written $\abs F_M$, and $\abs F_{r,s}:=\abs F_{D(r,s)}$, $\abs F_r:=\abs F_{S(r)}$.

All vectors are column vectors, and we identify $z=(x,y)\in\C^{2n}$ with the column vector $\left(\begin{smallmatrix}x\\y\end{smallmatrix}\right)$. For a vector valued function $F$ we denote by $F_\xi$ or $F_\zeta$ its Jacobian matrix with respect to $\xi$ or $\zeta$. For a scalar function $F(x,y)$, however, $F_x$ and $F_y$ denote the gradients, and $F_{yy}$ the Hessian with respect to $y$. We write $\partial_\omega=\sum_j\omega_j\,\partial/\partial x_j$, and for a multi-index $\beta\in\N_0^n$ we write $\partial^\beta$, $\abs\beta=\beta_1+\dots+\beta_n$ and $\beta!=\beta_1!\cdots\beta_n!$.

\subsection{Elementary estimates}
\begin{lemma}\label{lem:cauchy}
Let $G\subseteq\C^m$ be open and $F\colon G\to\C^l$ analytic and bounded by $B$.
\begin{enumerate}
\item \emph{(Cauchy's estimate)} If the ball $\{z':\abs{z'-z}<\sigma\}$ lies in $G$, then $\abs{F_z(z)}\le B/\sigma$.
\item \emph{(Mean value inequality)} If $G$ is convex and $\abs{F_z}\le L$ on $G$, then $\abs{F(z)-F(z')}\le L\abs{z-z'}$ for $z,z'\in G$.
\item \emph{(Cauchy's inequality on polydiscs)} If the polydisc $\{z':\abs{z'_j-z_j}<\sigma\ \text{for all }j\}$ lies in $G$, then $\abs{\partial^\beta F(z)}\le\beta!\,B\,\sigma^{-\abs\beta}$ for every multi-index $\beta$.
\end{enumerate}
\end{lemma}

\begin{proof}
(1) For $w\in\C^m$ with $\abs w\le1$, the function $t\mapsto F(z+tw)$ is analytic for $\abs t<\sigma$ and bounded by $B$, so $\abs{F_z(z)w}\le B/\sigma$ by Cauchy's inequality in one variable; take the supremum over $w$. (2) follows from $F(z)-F(z')=\int_0^1F_z(z'+t(z-z'))(z-z')\,dt$. (3) is Cauchy's inequality in several variables, applied to each component; note that for the maximum norm the polydisc is the ball of radius $\sigma$.
\end{proof}

Part (1) and (2) are \cite[Lemma~2.1]{P1}; part (3) is added here. We shall use (1) and (3) in particular on the strips $S(\rho)$: every ball of radius $\sigma$ around a point of $S(\rho-\sigma)$ lies in $S(\rho)$.

\subsection{Simple canonical transformations}
Let $J=\left(\begin{smallmatrix}0&E\\-E&0\end{smallmatrix}\right)$. A continuously differentiable map $W\colon G\to\C^{2n}$, $G\subseteq\C^{2n}$ open, is \emph{canonical} if $W_\zeta^TJW_\zeta=J$ on $G$. Canonical maps transform solutions of the Hamiltonian system with Hamiltonian $H\circ W$ into solutions of the system with Hamiltonian $H$.

\begin{definition}
Let $r,s>0$. An analytic canonical map $W=(u,w)\colon D(r,s)\to\C^{2n}$ is called a \emph{simple canonical transformation} if its first component $u$ depends only on $\xi$, and if $W-\id\in P_{2n}(r,s)$.
\end{definition}

\begin{lemma}\label{lem:simple}
Let $W=(u,w)\colon D(r,s)\to\C^{2n}$ be a simple canonical transformation. Then $u_\xi(\xi)$ is invertible,
\begin{equation}\label{eq:simple}
  w(\xi,\eta)=w(\xi,0)+u_\xi(\xi)^{-T}\eta\qquad\text{and}\qquad u_\xi^T\,w_\xi=w_\xi^T\,u_\xi\quad\text{on }D(r,s).
\end{equation}
\end{lemma}

\begin{proof}
Writing out $W_\zeta^TJW_\zeta=J$ with $W_\zeta=\left(\begin{smallmatrix}u_\xi&0\\w_\xi&w_\eta\end{smallmatrix}\right)$ gives $u_\xi^Tw_\xi-w_\xi^Tu_\xi=0$ and $u_\xi^Tw_\eta=E$. Hence $u_\xi$ is invertible and $w_\eta=u_\xi^{-T}$ does not depend on $\eta$, so $w$ is affine in $\eta$.
\end{proof}

This is \cite[Lemma~2.4]{P1}; see also \cite[Theorem~A.9]{Albrecht07a}. By \eqref{eq:simple}, a simple canonical transformation extends to an analytic canonical map on $S(r)\times\C^n$, given by the same formula. In particular, if $Z=(X,\cdot)$ is a simple canonical transformation and $Z(\xi,0)=(X(\xi),Y(\xi))$, then
\begin{equation}\label{eq:Zaffine}
  Z(\xi,\eta)=\bigl(X(\xi),\,Y(\xi)+X_\xi(\xi)^{-T}\eta\bigr).
\end{equation}

\subsection{Inverse maps on complex strips}
The following lemma is new compared with \cite{P1}. It provides inverses of maps close to the identity, not only on $\R^n$ but on complex strips, which we need in order to describe a torus as a graph over the angular variables.

\begin{lemma}\label{lem:inverse}
Let $0<2b<a$, and let $F\colon S(a)\to\C^n$ be analytic, such that $F-\id$ is $2\pi$-periodic and real for real arguments, and $\abs{F_\xi-E}\le\frac12$ on $S(a)$. Then:
\begin{enumerate}
\item $F$ is injective on $S(a)$, and its restriction to $\R^n$ is a diffeomorphism of $\R^n$.
\item There is an analytic map $G\colon S(b)\to S(2b)$ with $F\circ G=\id$ on $S(b)$, such that $G-\id$ is $2\pi$-periodic and real for real arguments, and $\abs{\im G(x)}\le2\abs{\im x}$. On $\R^n$, $G$ is the inverse of $F$.
\item If $\xi\in S(a)$ and $F(\xi)\in S(b)$, then $G(F(\xi))=\xi$.
\end{enumerate}
\end{lemma}

\begin{proof}
Put $\varphi:=F-\id$. Since $\abs{\varphi_\xi}\le\frac12$, the mean value inequality on the convex set $S(a)$ gives
\[
  \abs{\varphi(\xi)-\varphi(\xi')}\le\tfrac12\abs{\xi-\xi'}\qquad\text{for }\xi,\xi'\in S(a).
\]
In particular $\abs{\varphi(\xi)}\le\abs{\varphi(\re\xi)}+\frac12\abs{\im\xi}$, so $\varphi$ is bounded on $S(a)$ by periodicity. Moreover $\abs{F(\xi)-F(\xi')}\ge\abs{\xi-\xi'}-\frac12\abs{\xi-\xi'}=\frac12\abs{\xi-\xi'}$, so $F$ is injective on $S(a)$. Since $\varphi$ is real on $\R^n$, we also have
\[
  \abs{\im\varphi(\xi)}=\abs{\im\bigl(\varphi(\xi)-\varphi(\re\xi)\bigr)}\le\tfrac12\abs{\im\xi}.
\]

Now fix $x\in S(b)$ and consider the iteration $G_0(x):=x$, $G_{m+1}(x):=x-\varphi(G_m(x))$. We claim that $\abs{\im G_m(x)}\le2\abs{\im x}$ for all $m$. This is clear for $m=0$, and if it holds for $m$, then $G_m(x)\in S(2b)\subseteq S(a)$, so $G_{m+1}(x)$ is defined and $\abs{\im G_{m+1}(x)}\le\abs{\im x}+\frac12\cdot2\abs{\im x}=2\abs{\im x}$. Hence all $G_m$ are analytic maps from $S(b)$ into $S(2b)$. Moreover $\abs{G_{m+1}(x)-G_m(x)}=\abs{\varphi(G_m(x))-\varphi(G_{m-1}(x))}\le\frac12\abs{G_m(x)-G_{m-1}(x)}$, hence $\abs{G_{m+1}-G_m}\le2^{-m}\abs\varphi_a$ on $S(b)$. Therefore the $G_m$ converge uniformly on $S(b)$ to an analytic map $G$ with $G(x)=x-\varphi(G(x))$, that is, $F(G(x))=x$, and $\abs{\im G(x)}\le2\abs{\im x}<2b$. By induction, each $G_m-\id$ is $2\pi$-periodic and real for real arguments, and so is $G-\id$.

On $\R^n$, the identity $F\circ G=\id$ shows that $F$ is surjective; together with the injectivity, $F|_{\R^n}$ is bijective with inverse $G|_{\R^n}$, and it is a diffeomorphism since $F_\xi$ is invertible. This proves (1) and (2). For (3), let $\xi\in S(a)$ with $F(\xi)\in S(b)$. Then $G(F(\xi))\in S(2b)\subseteq S(a)$ and $F(G(F(\xi)))=F(\xi)$, so $G(F(\xi))=\xi$ by the injectivity of $F$ on $S(a)$.
\end{proof}

We write $F^{-1}:=G$ for the map of Lemma~\ref{lem:inverse}; by (2) and (3) this is consistent with the usual inverse on $\R^n$.

\subsection{Analytic approximation}
The following theorem is \cite[Theorem~2.6]{P1}, that is, \cite[Theorem~2.18]{Albrecht07} specialized to functions that are periodic in all variables.

\begin{theorem}[Approximation]\label{thm:approx}
Let $\nu,m\ge1$ and let $f\colon\R^\nu\to\R$ be $2\pi$-periodic in each variable and $m$ times continuously differentiable. Let $K$ be an increasing function which majorizes the moduli of continuity of $\partial^mf/\partial z_j^m$, $j=1,\dots,\nu$. Let $(\varrho_k)_{k\ge0}$ be a decreasing null sequence of positive numbers with $\varrho_0\le1$. Then there are a constant $\ca>0$, depending only on $\nu$ and $m$, and functions $f_k$ which are analytic and bounded on $S'(\varrho_k)=\{z\in\C^\nu:\abs{\im z}<\varrho_k\}$, $2\pi$-periodic in each variable and real for real arguments, such that
\begin{align*}
  \abs{f-f_k}_{\R^\nu}&\le\ca\,K(\varrho_k)\,\varrho_k^{\,m}, &
  \abs{\nabla f-\nabla f_k}_{\R^\nu}&\le\ca\,K(\varrho_k)\,\varrho_k^{\,m-1},\\
  \abs{f_k-f_{k-1}}_{S'(\varrho_k)}&\le\ca\,K(\varrho_{k-1})\,\varrho_{k-1}^{\,m}, &
  \abs{f_k}_{S'(\varrho_k)}&\le\ca\,\abs f_{\R^\nu}.
\end{align*}
\end{theorem}

\section{The analytic KAM theorem and the graph}\label{sec:analytic}

\subsection{Statement}
Throughout this section, $n\ge2$, $\tau\ge n-1$, $\gamma>0$, $\omega$ satisfies \eqref{eq:dioph}, and $C\in\R^{n\times n}$ is symmetric and invertible. A function $N\in P(r,s)$ is called a \emph{normal form} if there is $a\in\R$ with $N(x,0)=a$ and $N_y(x,0)=\omega$ for all $x\in S(r)$; then $\{y=0\}$ is an invariant torus of the Hamiltonian system with Hamiltonian $N$, with the flow $x(t)=x_0+\omega t$.

\begin{theorem}[Analytic KAM theorem]\label{thm:analytic}
There are constants $\cs\in(0,1]$ and $\Cs\ge1$, depending only on $n$, $\tau$, $\gamma$, $\abs C$ and $\abs{C^{-1}}$, with the following property. Let $0<r\le1$, $s:=r^{\tau+1}$, let $N\in P(r,s)$ be a normal form with
\begin{equation}\label{eq:Qhyp}
  \abs{N_{yy}-C}_{r,s}\le\frac{1}{4\abs{C^{-1}}},
\end{equation}
and let $R\in P(r,s)$ with $\abs R_{r,s}\le\vartheta s^2$, where $0<\vartheta\le\cs$. Put $H:=N+R$. Then there is a simple canonical transformation $W=(u,w)\colon D(r/2,s/2)\to D(r,s)$ such that $N_+:=H\circ W\in P(r/2,s/2)$ is a normal form, and
\begin{align}
  \abs{W_\zeta-E}_{r/2,s/2}&\le\Cs\vartheta,\label{eq:Wder}\\
  \abs{W(\xi,0)-(\xi,0)}&\le\Cs\vartheta\,r\qquad\text{for }\xi\in S(r/2),\label{eq:Wzero}\\
  \abs{w(\xi,0)}&\le\Cs\vartheta\,s\qquad\text{for }\xi\in S(r/16),\label{eq:wsmall}\\
  \abs{(N_+)_{\eta\eta}-C}_{r/2,s/2}&\le(1+\Cs\vartheta)\,\abs{N_{yy}-C}_{r,s}+(1+\abs C)\,\Cs\vartheta.\label{eq:Hess}
\end{align}
\end{theorem}

Since $N_+=H\circ W$ is a normal form, $\{\eta=0\}$ is an invariant torus of $H\circ W$ with linear flow of frequency $\omega$, and its image under $W$ is an invariant torus of $H$. The estimate \eqref{eq:wsmall} says that this torus is displaced in the direction of the action variables only by $O(\vartheta s)$, while \eqref{eq:Wzero} allows a displacement of order $\vartheta r$ in the direction of the angles. Since $s=r^{\tau+1}$ is much smaller than $r$, the graph of the torus moves much less than its parametrization.

\emph{Relation to \cite{P1}.} Theorem~\ref{thm:analytic} is a variant of \cite[Theorem~3.1]{P1} for general normal forms, with the same constants. In \cite[Theorem~3.1]{P1}, $N$ is the quadratic normal form $a+\langle\omega,y\rangle+\frac12\langle y,Q(x)y\rangle$, and $H\circ W$ is split into a quadratic normal form $a_++\langle\omega,\eta\rangle+\frac12\langle\eta,Q_+(\xi)\eta\rangle$ and a remainder $R_\ast$ of order $\abs\eta^3$, with $\abs{Q_+-Q}_{r/2}\le\Cs\vartheta$ and $\abs{R_\ast}\le\Cs\vartheta\abs\eta^3/s$. Here no such splitting is made: only the Hessian of the normal form $H\circ W$ is estimated, and \eqref{eq:Hess} takes the place of these two estimates. For quadratic $N$, \eqref{eq:Hess} is weaker than the estimates of \cite{P1}, so \cite[Theorem~3.1]{P1} is not a special case of Theorem~\ref{thm:analytic}; for our purpose \eqref{eq:Hess} suffices. The estimates \eqref{eq:Wder} and \eqref{eq:Wzero} are those of \cite[Theorem~3.1]{P1}; \eqref{eq:wsmall} and \eqref{eq:Hess} are new. In the proof of \cite[Theorem~3.1]{P1}, only the bound $\abs{w(\xi,0)}\le s_0/4\le s/32$ was obtained, which is not proportional to $\vartheta$.

\subsection{The Newton step}
The proof of Theorem~\ref{thm:analytic} in \cite{P1} is a Newton iteration, and we recall its structure. Each step solves the linearized equation $R+\{N,\Delta S\}-\Delta N=0$ for a function $\Delta S(x,y)=\langle\lambda,x\rangle+U(x)+\langle V(x),y\rangle$ \cite[Lemma~3.3]{P1}, and the new coordinates are given by the time-one map of the Hamiltonian flow of $\Delta S$ \cite[Lemma~3.4]{P1}. The result is the following lemma, which we state in full, including one additional estimate.

\begin{lemma}[Newton step]\label{lem:step}
There is a constant $c_N\ge1$, depending only on $n$, $\tau$, $\gamma$, $\abs C$ and $\abs{C^{-1}}$, with the following property. Let $0<6\delta<r\le1$ and $0<s\le\delta^{\tau+1}$. Let $H=N+R$, where $N\in P(r,s)$ is a normal form with $\abs{N_{yy}-C}_{r,s}\le1/(2\abs{C^{-1}})$ and $R\in P(r,s)$ satisfies $\abs R_{r,s}\le M\le s^2/c_N$. Then there are a simple canonical transformation $Z\colon D(r-6\delta,s/8)\to D(r-5\delta,s/4)$ and a normal form $N_+\in P(r-6\delta,s/8)$ such that $R_+:=H\circ Z-N_+$ satisfies
\begin{align}
  \abs{R_+}_{r-6\delta,s/8}&\le c_N\frac{M^2}{s^2}, &
  \abs{(N_+)_{yy}-N_{yy}}_{r-6\delta,s/8}&\le c_N\frac{M}{s^2},\label{eq:step1}\\
  \abs{Z_\zeta-E}_{r-6\delta,s/8}&\le c_N\frac{M}{s^2}, &
  \abs{Z-\id}_{r-6\delta,s/8}&\le c_N\frac{M}{s\delta^\tau}.\label{eq:step2}
\end{align}
Moreover, the second component of $Z(\xi,0)$ is bounded by $c_NM/s$ for $\xi\in S(r-6\delta)$.
\end{lemma}

\begin{proof}
Everything except the last statement is \cite[Lemma~3.5]{P1}. For the last statement we recall how $Z$ is obtained. Lemma~3.3 of \cite{P1} provides $\lambda\in\R^n$, $U\in P(r-\delta)$ and $V\in P_n(r-3\delta)$, and with $G:=\lambda+U_x+V_x^Ty$ the transformation $Z$ is the time-one map of the system $\dot x=V(x)$, $\dot y=-G(x,y)$, restricted to $D(r-6\delta,s/8)$. In the proof of \cite[Lemma~3.5]{P1}, \cite[Lemma~3.4]{P1} is applied with $\rho=r-4\delta$, $\varepsilon=2\delta$, $\sigma=s/4$ and bounds
\[
  \abs V_\rho\le A:=c_1\frac M{s\delta^\tau},\qquad\abs G_{\rho,\sigma}\le B:=c_1\frac Ms,
\]
where $c_1\le c_N$ is the constant of \cite[Lemma~3.3]{P1}. Let $(x(t),y(t))$ be the solution with initial value $(\xi,0)$, $\xi\in S(r-6\delta)$. As long as it stays in $D(\rho,\sigma)$, we have $\abs{\dot y}=\abs G\le B$, hence $\abs{y(t)}\le Bt$; and by \cite[Lemma~3.4]{P1} it stays there for $0\le t\le1$. Hence the second component $y(1)$ of $Z(\xi,0)$ is bounded by $B\le c_NM/s$.
\end{proof}

Note that the bound $c_NM/s$ for the second component is much better than the bound $c_NM/(s\delta^\tau)$ for $Z-\id$ as a whole, which is dominated by the first component, the shift $A$ in the angles. As in \cite{P1}, Lemma~\ref{lem:step} is stated for general normal forms $N$, subject only to the condition on $N_{yy}$ on the whole domain $D(r,s)$; this is what allows Theorem~\ref{thm:analytic} in the generality stated.

\subsection{The iteration}
We recall the iteration of \cite[Section~3.4]{P1}. Let $c_N$ be the constant of Lemma~\ref{lem:step}, and
\begin{equation}\label{eq:cstar}
  t_{\max}:=\min\Bigl\{4^{-4(\tau+1)},\ \frac1{8\abs{C^{-1}}},\ \frac1{20n}\Bigr\},\qquad
  \cs:=\frac{t_{\max}}{c_N\,32^{2(\tau+1)}},\qquad \Cs:=15n\,c_N\,32^{2(\tau+1)} .
\end{equation}
Let $r$, $s=r^{\tau+1}$, $N$, $R$, $H=N+R$ and $\vartheta\le\cs$ be as in Theorem~\ref{thm:analytic}, put $t_0:=c_N32^{2(\tau+1)}\vartheta\le t_{\max}$, and for $j\ge0$
\[
  \delta_j:=\frac{r}{32}\,4^{-j},\qquad s_j:=\delta_j^{\tau+1},\qquad r_j:=\frac34r+8\delta_j,\qquad t_j:=t_0^{(3/2)^j},\qquad M_j:=\frac{s_j^2\,t_j}{c_N}.
\]
Then $r_j\downarrow\frac34r$, $r_j-r_{j+1}=6\delta_j$, $s_{j+1}\le s_j$, $s_0=s/32^{\tau+1}$, $t_{j+1}\le\frac12t_j$ and $\sum_jt_j\le2t_0$.

By \cite[Section~3.4]{P1} there are simple canonical transformations $Z_j\colon D(r_{j+1},s_{j+1})\to D(r_j-5\delta_j,s_j/4)$, obtained from Lemma~\ref{lem:step} with $r=r_j$, $\delta=\delta_j$, $s=s_j$ and $M=M_j$, such that the compositions
\[
  W_0:=\id,\qquad W_{j+1}:=W_j\circ Z_j=Z_0\circ\dots\circ Z_j,
\]
transform $H$ into $N_j+R_j$ on $D(r_j,s_j)$, with a normal form $N_j$ and
\begin{equation}\label{eq:NjRj}
  \abs{R_j}_{r_j,s_j}\le M_j,\qquad\abs{(N_j)_{yy}-N_{yy}}_{r_j,s_j}\le\sum_{l<j}t_l .
\end{equation}
In \cite[Section~3.4]{P1} the induction starts with the quadratic normal form $N_0=a+\langle\omega,y\rangle+\frac12\langle y,Q(x)y\rangle$ and $R_0=R$; here it starts with $N_0:=N$ and $R_0:=R$, and \eqref{eq:NjRj} holds for $j=0$ since $D(r_0,s_0)\subseteq D(r,s)$. The only property of $N_0$ used in the induction step is the condition on the Hessian: by \eqref{eq:Qhyp}, \eqref{eq:NjRj} and $\sum_lt_l\le2t_0\le1/(4\abs{C^{-1}})$, we have $\abs{(N_j)_{yy}-C}_{r_j,s_j}\le1/(2\abs{C^{-1}})$, so that Lemma~\ref{lem:step} applies, and the second estimate in \eqref{eq:NjRj} for $j+1$ follows from \eqref{eq:step1} with $c_NM_j/s_j^2=t_j$. By Lemma~\ref{lem:step}, \eqref{eq:step2}, and $c_NM_j/s_j^2=t_j$, $c_NM_j/s_j=t_js_j$,
\begin{equation}\label{eq:Zj}
  \abs{(Z_j)_\zeta-E}_{r_{j+1},s_{j+1}}\le t_j,\qquad\text{the second component of }Z_j(\xi,0)\text{ is bounded by }t_js_j,
\end{equation}
the latter for $\xi\in S(r_{j+1})$. Moreover \cite[Section~3.4]{P1} shows
\begin{equation}\label{eq:Wj}
  \abs{(W_j)_\zeta-E}_{r_j,s_j}\le3t_0,\qquad\abs{W_{j+1}-W_j}_{r_{j+1},s_{j+1}}\le2t_j\delta_j .
\end{equation}
Write $W_j=(u_j,w_j)$ and $v_j:=w_j(\cdot,0)$. All the sets $D(r_j,s_j)$ contain $S(3r/4)\times\{0\}$. By \eqref{eq:Wj}, $u_j\to u$ and $v_j\to v$ uniformly on $S(3r/4)$, and the transformation of Theorem~\ref{thm:analytic} is
\[
  W(\xi,\eta)=\bigl(u(\xi),\,v(\xi)+u_\xi(\xi)^{-T}\eta\bigr),
\]
restricted to $D(r/2,s/2)$. In particular $w(\xi,0)=v(\xi)$. The following is shown in \cite[Section~3.4]{P1} without using the special form of $N_0$, only \eqref{eq:Zj}, \eqref{eq:Wj} and the bound $\abs{v}_{3r/4}\le s_0/4$, which comes from the fact that every $W_j(\xi,0)$ lies in the image of $Z_0$: the estimates \eqref{eq:Wder} and \eqref{eq:Wzero} hold,
\begin{equation}\label{eq:uinv}
  \abs{u_\xi^{-1}-E}\le4t_0,\qquad\abs{u_\xi^{-T}-E}\le4nt_0\le\tfrac15\qquad\text{on }S(3r/4),
\end{equation}
and $W$, given by the same formula, maps $D(r/2,5s/8)$ into $D(r,s)$. It remains to prove that $N_+$ is a normal form, and the estimates \eqref{eq:Hess} and \eqref{eq:wsmall}.

\subsection{The new normal form}
\begin{proof}[Proof that $N_+$ is a normal form, and of \eqref{eq:Hess}]
Since $W$ maps $D(r/2,5s/8)$ into $D(r,s)$, where $H$ is analytic and bounded, $N_+=H\circ W$ is defined, analytic and bounded on $D(r/2,5s/8)$; it is periodic in $\xi$ and real for real arguments, since $W-\id$ is. In particular $N_+\in P(r/2,s/2)$.

\emph{Normal form.} This part is taken over from \cite[Section~3.4]{P1}, where it does not use the special form of $N_0$. Let $\xi\in S(r/2)$. Then $(\xi,0)\in D(r_j,s_j)$, where $H\circ W_j=N_j+R_j$. Since $W_j(\xi,0)\to W(\xi,0)\in D(r,s)$, $N_j(\xi,0)=:a_j$ is constant and $\abs{R_j}_{r_j,s_j}\le M_j\to0$, we get $N_+(\xi,0)=\lim_j(a_j+R_j(\xi,0))=\lim_ja_j=:a_+$; in particular the limit exists and does not depend on $\xi$. Next, $(H\circ W_j)_\eta(\xi,0)=u_{j,\xi}(\xi)^{-1}H_y(W_j(\xi,0))$, which converges to $u_\xi(\xi)^{-1}H_y(W(\xi,0))=(N_+)_\eta(\xi,0)$, because $u_{j,\xi}\to u_\xi$ locally uniformly on $S(3r/4)$ and, by $\abs{u_{j,\xi}-E}\le3t_0\le\frac12$ there, the inverses $u_{j,\xi}^{-1}$ are uniformly bounded, so that $u_{j,\xi}^{-1}\to u_\xi^{-1}$ as well. On the other hand it equals $\omega+(R_j)_\eta(\xi,0)$, and $\abs{(R_j)_\eta(\xi,0)}\le M_j/s_j\to0$ by Cauchy's estimate. Hence $(N_+)_\eta(\xi,0)=\omega$, and $N_+$ is a normal form.

\emph{The Hessian.} Let $(\xi,\eta)\in D(r/2,s/2)$, and write $N_+=N\circ W+R\circ W$. Since $W(\xi,\eta)=(u(\xi),v(\xi)+u_\xi(\xi)^{-T}\eta)$ is affine in $\eta$ with $W_\eta=\left(\begin{smallmatrix}0\\u_\xi^{-T}\end{smallmatrix}\right)$, we have
\[
  (N\circ W)_{\eta\eta}(\xi,\eta)=P\,A\,P^T,\qquad P:=u_\xi(\xi)^{-1},\quad A:=N_{yy}(W(\xi,\eta)),
\]
with $\abs{A-C}\le e:=\abs{N_{yy}-C}_{r,s}$, since $W(\xi,\eta)\in D(r,s)$. By \eqref{eq:uinv}, $\abs P\le1+4t_0$ and $\abs{P^T}\le1+4nt_0\le\frac65$, and $t_0\le1/(20n)$ gives $(1+4t_0)(1+4nt_0)\le1+(4n+5)t_0\le1+7nt_0$ for $n\ge2$. From
\[
  PAP^T-C=P(A-C)P^T+(P-E)\,C\,P^T+C\,(P^T-E)
\]
we get
\[
  \abs{(N\circ W)_{\eta\eta}(\xi,\eta)-C}\le(1+7nt_0)\,e+\bigl(\tfrac65\cdot4t_0+4nt_0\bigr)\abs C\le(1+7nt_0)\,e+7nt_0\abs C .
\]
For the second term, fix $\xi\in S(r/2)$. The function $\eta'\mapsto R(W(\xi,\eta'))$ is analytic on $\{\abs{\eta'}<5s/8\}$ and bounded by $\vartheta s^2$ there. For $\abs\eta<s/2$ the polydisc of radius $s/8$ around $\eta$ lies in this set, so Lemma~\ref{lem:cauchy}(3) gives $\abs{\partial_{\eta_i}\partial_{\eta_l}(R\circ W)(\xi,\eta)}\le2\vartheta s^2(8/s)^2=128\vartheta$ for all $i,l$, hence $\abs{(R\circ W)_{\eta\eta}(\xi,\eta)}\le128n\vartheta\le nt_0$, because $t_0=c_N32^{2(\tau+1)}\vartheta\ge32^4\vartheta$. Together, with $\Cs\vartheta=15nt_0$,
\[
  \abs{(N_+)_{\eta\eta}-C}_{r/2,s/2}\le(1+7nt_0)\,e+(7\abs C+1)\,nt_0\le(1+\Cs\vartheta)\,e+(1+\abs C)\,\Cs\vartheta .\qedhere
\]
\end{proof}

The proof shows where the quadratic structure of $N_0$ was used in \cite{P1}: if $N$ is quadratic in $y$, then so is $N\circ W$ in $\eta$, and the terms of order three in $H\circ W$ come only from $R\circ W$. For a general normal form, the corresponding terms are not separated from $N_+$, and only the Hessian has to be controlled.

\subsection{Proof of the estimate for the graph}
The bound $\abs v\le s_0/4$ obtained in \cite{P1} does not reflect the size of $R$, because $v_j=w_j(\cdot,0)$ changes also when the torus is merely reparametrized: by \eqref{eq:Wj}, $u_j$ moves by $O(t_0r)$, and a reparametrization of this size changes $v_j$ by an amount of the same order. We therefore describe the tori $W_j(\R^n\times\{0\})$ as graphs over the angular variables and estimate the graphs.

\begin{proof}[Proof of \eqref{eq:wsmall}]
\emph{Step 1: the decomposition of a Newton step on the torus.} For $\xi\in S(3r/4)$ write
\[
  Z_j(\xi,0)=\bigl(\xi+\alpha_j(\xi),\,\beta_j(\xi)\bigr).
\]
Since $S(3r/4)\subseteq S(r_{j+1})$, \eqref{eq:Zj} gives $\abs{\beta_j}_{3r/4}\le t_js_j$, and, since the Jacobian of $\xi\mapsto\xi+\alpha_j(\xi)$ is the upper left block of $(Z_j)_\zeta$, also $\abs{\alpha_{j,\xi}}_{3r/4}\le t_j\le\frac12$. The map $\alpha_j$ is $2\pi$-periodic and real for real arguments. Similarly, by \eqref{eq:Wj}, $\abs{u_{j,\xi}-E}_{3r/4}\le3t_0\le\frac12$, and $u_j-\id$ is periodic and real.

\emph{Step 2: inverse maps.} By Lemma~\ref{lem:inverse} with $a=3r/4$:
\begin{itemize}
\item with $b=r/8$, the map $u_j$ has an analytic inverse $u_j^{-1}\colon S(r/8)\to S(r/4)$;
\item with $b=r/4$, the map $\id+\alpha_j$ has an analytic inverse $(\id+\alpha_j)^{-1}\colon S(r/4)\to S(r/2)$.
\end{itemize}
For $j=0$ we have $u_0=\id$.

\emph{Step 3: the graphs.} Put
\[
  \Gamma_j:=v_j\circ u_j^{-1}\qquad\text{on }S(r/8).
\]
For real arguments, $\Gamma_j$ describes the torus $W_j(\R^n\times\{0\})=\{(u_j(\xi),v_j(\xi))\}$ as the graph $\{(x,\Gamma_j(x))\}$ over the angular variables. Note $\Gamma_0=0$.

\emph{Step 4: a recursion for the graphs.} Since $W_{j+1}=W_j\circ Z_j$, we have $W_{j+1}(\xi,0)=W_j(\xi+\alpha_j(\xi),\beta_j(\xi))$, and \eqref{eq:Zaffine} for $W_j$ gives
\[
  u_{j+1}=u_j\circ(\id+\alpha_j),\qquad v_{j+1}=v_j\circ(\id+\alpha_j)+\bigl(u_{j,\xi}^{-T}\circ(\id+\alpha_j)\bigr)\,\beta_j
\]
on $S(3r/4)$. For $x\in S(r/8)$ put $y:=u_j^{-1}(x)\in S(r/4)$ and $\xi:=(\id+\alpha_j)^{-1}(y)\in S(r/2)$. Then $u_{j+1}(\xi)=u_j(y)=x$, so $\xi$ is a preimage of $x$ under $u_{j+1}$ in $S(r/2)\subseteq S(3r/4)$. The map $u_{j+1}$ also satisfies the assumptions of Lemma~\ref{lem:inverse} with $a=3r/4$, and by the injectivity of $u_{j+1}$ on $S(3r/4)$ we get $u_{j+1}^{-1}(x)=\xi$. Therefore
\[
  \Gamma_{j+1}(x)=v_{j+1}(\xi)=v_j(y)+u_{j,\xi}(y)^{-T}\beta_j(\xi)=\Gamma_j(x)+u_{j,\xi}(y)^{-T}\,\beta_j\bigl((\id+\alpha_j)^{-1}(y)\bigr),
\]
that is,
\begin{equation}\label{eq:Gammarec}
  \Gamma_{j+1}=\Gamma_j+\Bigl(u_{j,\xi}^{-T}\,\bigl(\beta_j\circ(\id+\alpha_j)^{-1}\bigr)\Bigr)\circ u_j^{-1}\qquad\text{on }S(r/8).
\end{equation}
This formula expresses the observation that the reparametrization $\id+\alpha_j$ does not change the graph; only $\beta_j$ does.

\emph{Step 5: estimates for the graphs.} By Step~1 and the Neumann series, $\abs{u_{j,\xi}^{-1}}\le2$ and hence $\abs{u_{j,\xi}^{-T}}\le2n$ on $S(3r/4)$. The argument of $\beta_j$ in \eqref{eq:Gammarec} lies in $S(r/2)\subseteq S(3r/4)$, where $\abs{\beta_j}\le t_js_j$. Hence
\[
  \abs{\Gamma_{j+1}-\Gamma_j}_{r/8}\le2n\,t_js_j,
\]
and, since $\Gamma_0=0$, $s_l\le s_0$ and $\sum_lt_l\le2t_0$,
\[
  \abs{\Gamma_j}_{r/8}\le2n\sum_{l<j}t_ls_l\le4n\,t_0s_0\qquad\text{for all }j.
\]

\emph{Step 6: back to $v$.} Let $\xi\in S(r/16)$. Since $u_j$ is real for real arguments, the mean value inequality gives
\[
  \abs{\im u_j(\xi)}\le\abs{u_j(\xi)-u_j(\re\xi)}\le(1+3t_0)\abs{\im\xi}<\frac r8 .
\]
So $u_j(\xi)\in S(r/8)$, and Lemma~\ref{lem:inverse}(3) gives $u_j^{-1}(u_j(\xi))=\xi$, hence $v_j(\xi)=\Gamma_j(u_j(\xi))$. Therefore $\abs{v_j}_{r/16}\le4nt_0s_0$ for all $j$, and in the limit $j\to\infty$, with $t_0=c_N32^{2(\tau+1)}\vartheta$ and $s_0=s/32^{\tau+1}$,
\[
  \abs v_{r/16}\le4n\,t_0s_0=4n\,c_N32^{\tau+1}\,\vartheta s\le15n\,c_N32^{2(\tau+1)}\,\vartheta s=\Cs\vartheta s .
\]
Since $w(\xi,0)=v(\xi)$, this is \eqref{eq:wsmall}.
\end{proof}

\section{The modified iteration}\label{sec:iteration}

\subsection{Approximation and scales}
Let $K$ be defined by \eqref{eq:K}. Then $K$ is increasing, positive on $(0,1]$, $K(\delta)\to0$ for $\delta\to0$, it majorizes each $K_j$, and $K(N\delta)\le NK(\delta)$ for $N\in\N$, by the triangle inequality. By \eqref{eq:dini}, $\int_0^1K(\delta)\,\delta^{-1}\,d\delta<\infty$.

Let $\cs$ and $\Cs$ be the constants of Theorem~\ref{thm:analytic} with $\tau=n-1$; they depend only on $n$, $\gamma$ and $C$. With $\delta_0\in(0,\frac12]$ to be chosen below, we put
\[
  \delta_k:=2^{-k}\delta_0,\qquad s_k:=\delta_k^{\,n}=\delta_k^{\tau+1},\qquad\varrho_k:=2\delta_k.
\]
Then $\varrho_0\le1$, $s_k\le\delta_k$, and $D(\delta_{k+1},s_{k+1})\subseteq D(\delta_k/2,s_k/2)$, since $s_{k+1}=2^{-n}s_k\le s_k/2$. Theorem~\ref{thm:approx}, applied with $\nu=2n$, $m=2n$, $f=h$ and the sequence $(\varrho_k)$, gives analytic functions $h_k$ on $S'(\varrho_k)$. Let
\[
  H_k(x,y):=a+\langle\omega,y\rangle+\tfrac12\langle y,Cy\rangle+h_k(x,y).
\]
Using $K(2\delta_k)\le2K(\delta_k)$ and $\varrho_k^{2n}=2^{2n}\delta_k^{2n}=2^{4n}s_{k+1}^2$, we obtain
\begin{equation}\label{eq:hdiff}
  \abs{h_{k+1}-h_k}_{S'(\delta_k)}\le\ca K(\varrho_k)\varrho_k^{2n}\le b_k\,s_{k+1}^2,\qquad b_k:=2^{4n+1}\ca\,K(\delta_k),
\end{equation}
where $S'(\delta_k)=S'(\varrho_{k+1})$.

\emph{Relation to \cite{P1}.} In \cite[Section~4.2]{P1} we had $\delta_k=q^k\delta_0$ with $q=\min\{\frac12,(2\Cs)^{-1/n}\}$, so that $\Cs q^n\le\frac12$. This condition ensured that the cubic remainder of one step becomes small on the domain of the next step. In the present iteration there is no such remainder, and $q=\frac12$ suffices.

\subsection{The numbers \texorpdfstring{$\vartheta_k$}{theta k}}
We shall apply Theorem~\ref{thm:analytic} in step $k$ with $r=\delta_k$, $s=s_k$ and $\vartheta=\vartheta_k$, where
\begin{equation}\label{eq:theta}
  \vartheta_0:=b_0,\qquad\vartheta_{k+1}:=b_k\qquad(k\ge0).
\end{equation}
In step $k+1$, the perturbation consists only of the new correction $h_{k+1}-h_k$; the terms of order three and higher in the action variables, which are left over from the previous steps, are part of the normal form.

\emph{Relation to \cite{P1}.} In \cite[(4.2)]{P1} we had $\vartheta_{k+1}=\frac12\vartheta_k+b_k$, where the first summand accounted for the cubic remainder $R_\ast$ of the previous step, treated as part of the next perturbation. That is enough for $\sum_k\vartheta_k<\infty$, but not for \eqref{eq:thetaK} below: the numbers $\vartheta_k$ may remember the larger values $K(\delta_j)$, $j<k$, for too long. Keeping these terms in the normal form, which is possible by Theorem~\ref{thm:analytic} in the generality stated here, was suggested to us by Jonas Mahnkopp; it makes \eqref{eq:thetaK} immediate.

\begin{lemma}\label{lem:dini}
$\delta_0\in(0,\frac12]$ can be chosen, depending only on $n$, $\gamma$, $C$ and $K$, such that
\begin{equation}\label{eq:thetasum}
  \sum_{k=0}^\infty\vartheta_k\le\Theta:=\min\Bigl\{\cs,\ \frac{1}{6(1+\abs C)\Cs\abs{C^{-1}}},\ \frac{\log(3/2)}{\Cs}\Bigr\}.
\end{equation}
\end{lemma}

\begin{proof}
By \eqref{eq:theta}, $\sum_k\vartheta_k=b_0+\sum_kb_k\le2\sum_kb_k$. Since $K$ is increasing, $K(\delta_k)\log2\le\int_{\delta_k}^{\delta_{k-1}}K(t)\,t^{-1}\,dt$ for $k\ge1$, so
\[
  \sum_{k=0}^\infty\vartheta_k\le2^{4n+2}\ca\Bigl(K(\delta_0)+\frac1{\log2}\int_0^{\delta_0}\frac{K(t)}t\,dt\Bigr),
\]
and the right hand side tends to zero as $\delta_0\to0$, by \eqref{eq:dini}.
\end{proof}

This is the only place where the Dini condition is needed for the existence of the torus; it enters once more, through $\Lambda$, in the moduli of continuity. We fix $\delta_0$ as in Lemma~\ref{lem:dini} and put
\[
  \eA:=\frac{\vartheta_0\,s_0^2}{\ca}=2^{4n+1}K(\delta_0)\,\delta_0^{2n}>0 .
\]
Lemma~\ref{lem:dini} and the definition of $\eA$ correspond to \cite[Lemma~4.1]{P1}, with the new $\delta_k$ and $\vartheta_k$, and with the second entry of $\Theta$ adapted to \eqref{eq:Hess}. Moreover, since $\vartheta_0=b_0$ and $\vartheta_k=b_{k-1}=2^{4n+1}\ca K(2\delta_k)\le2^{4n+2}\ca K(\delta_k)$ for $k\ge1$,
\begin{equation}\label{eq:thetaK}
  \vartheta_k\le c_\vartheta K(\delta_k)\quad\text{for all }k\ge0,\qquad c_\vartheta:=2^{4n+2}\ca .
\end{equation}

\subsection{The iteration}
\begin{proposition}\label{prop:iter}
Let $\abs h_{\R^{2n}}\le\eA$. Then for every $k\ge0$ there is a simple canonical transformation $Z_k$ on $D(\delta_k/2,s_k/2)$ with values in $S'(\delta_k)$ such that
\begin{equation}\label{eq:normal}
  N_k:=H_k\circ Z_k\in P(\delta_k/2,s_k/2)\quad\text{is a normal form},
\end{equation}
and, with $\Sigma_k:=\sum_{l\le k}\vartheta_l$,
\begin{align}
  \abs{(Z_k)_\zeta-E}_{\delta_k/2,s_k/2}&\le\exp(\Cs\Sigma_k)-1\le\frac12,\label{eq:p1}\\
  \abs{(N_k)_{\eta\eta}-C}_{\delta_k/2,s_k/2}&\le(1+\abs C)\,\Cs\Sigma_k\exp(\Cs\Sigma_k)\le\frac{1}{4\abs{C^{-1}}},\label{eq:p2}\\
  \abs{Z_k(\xi,0)-Z_{k-1}(\xi,0)}&\le\tfrac32\Cs\vartheta_k\,\delta_k\qquad\text{for }\xi\in S(\delta_k/2),\label{eq:p4}
\end{align}
where $Z_{-1}:=\id$. Moreover, $Z_0=W$ and $Z_{k+1}=Z_k\circ W$ for $k\ge0$, where $W$ is the transformation given by Theorem~\ref{thm:analytic} with $r=\delta_{k+1}$, $s=s_{k+1}$, $\vartheta=\vartheta_{k+1}$ and $N=N_k$, $R=(h_{k+1}-h_k)\circ Z_k$ (respectively with $r=\delta_0$, $s=s_0$, $\vartheta=\vartheta_0$ and $N=a+\langle\omega,y\rangle+\frac12\langle y,Cy\rangle$, $R=h_0$ for $Z_0$).
\end{proposition}

\begin{proof}
The second inequalities in \eqref{eq:p1} and \eqref{eq:p2} follow from \eqref{eq:thetasum}: $\Cs\Sigma_k\le\log\frac32$ gives $\exp(\Cs\Sigma_k)-1\le\frac12$, and $(1+\abs C)\Cs\Sigma_k\le1/(6\abs{C^{-1}})$. We first note a consequence of \eqref{eq:p1}: if $\zeta\in D(\delta_k/2,s_k/2)$, then $\re\zeta$ lies in the same convex set and $Z_k(\re\zeta)$ is real, so $\abs{\im Z_k(\zeta)}\le\abs{Z_k(\zeta)-Z_k(\re\zeta)}\le\frac32\abs{\im\zeta}<\frac34\delta_k$, because $\abs{\im\eta}\le\abs\eta<s_k/2\le\delta_k/2$. Hence $Z_k$ maps $D(\delta_k/2,s_k/2)$ into $S'(\delta_k)$, once \eqref{eq:p1} is known. In particular $H_k\circ Z_k$ is then defined, since $S'(\delta_k)\subseteq S'(\varrho_k)$.

\emph{The case $k=0$.} On $D(\delta_0,s_0)\subseteq S'(\varrho_0)$ we have $H_0=N+h_0$ with the normal form $N:=a+\langle\omega,y\rangle+\frac12\langle y,Cy\rangle$, for which $N_{yy}=C$, and $\abs{h_0}\le\ca\abs h_{\R^{2n}}\le\ca\eA=\vartheta_0s_0^2$. Theorem~\ref{thm:analytic} with $r=\delta_0$, $R=h_0$ and $\vartheta=\vartheta_0\le\cs$ gives $W$, and we put $Z_0:=W$. Then \eqref{eq:normal} holds, \eqref{eq:p2} and \eqref{eq:p4} follow from \eqref{eq:Hess} with $N_{yy}-C=0$ and from \eqref{eq:Wzero}, and \eqref{eq:p1} from \eqref{eq:Wder} and $1+t\le e^t$.

\emph{From $k$ to $k+1$.} Since $Z_k$ maps $D(\delta_k/2,s_k/2)$ into $S'(\delta_k)=S'(\varrho_{k+1})$, where $h_{k+1}$ is defined, we have on $D(\delta_k/2,s_k/2)$
\[
  H_{k+1}\circ Z_k=N_k+R,\qquad R:=(h_{k+1}-h_k)\circ Z_k .
\]
The function $R$ is analytic, periodic in $\xi$, because $Z_k-\id$ is, and real for real arguments, and by \eqref{eq:hdiff} and \eqref{eq:theta}, $\abs R_{\delta_k/2,s_k/2}\le b_ks_{k+1}^2=\vartheta_{k+1}s_{k+1}^2$, with $\vartheta_{k+1}\le\cs$ by \eqref{eq:thetasum}. We restrict $N_k$ and $R$ to $D(\delta_{k+1},s_{k+1})\subseteq D(\delta_k/2,s_k/2)$. There $N_k$ is a normal form satisfying \eqref{eq:Qhyp}, by \eqref{eq:p2}. Theorem~\ref{thm:analytic} with $r=\delta_{k+1}$, $s=s_{k+1}$, $\vartheta=\vartheta_{k+1}$, $N=N_k$ and this $R$ gives $W\colon D(\delta_{k+1}/2,s_{k+1}/2)\to D(\delta_{k+1},s_{k+1})$, and we put $Z_{k+1}:=Z_k\circ W$. Then $N_{k+1}=H_{k+1}\circ Z_{k+1}=(N_k+R)\circ W$ is a normal form in $P(\delta_{k+1}/2,s_{k+1}/2)$ by Theorem~\ref{thm:analytic}, and \eqref{eq:Hess} and \eqref{eq:p2} for $k$ give
\begin{align*}
  \abs{(N_{k+1})_{\eta\eta}-C}_{\delta_{k+1}/2,s_{k+1}/2}&\le(1+\Cs\vartheta_{k+1})(1+\abs C)\Cs\Sigma_ke^{\Cs\Sigma_k}+(1+\abs C)\Cs\vartheta_{k+1}\\
  &\le(1+\abs C)\Cs\Sigma_{k+1}e^{\Cs\Sigma_{k+1}},
\end{align*}
by $1+\Cs\vartheta_{k+1}\le e^{\Cs\vartheta_{k+1}}$ and $1\le e^{\Cs\Sigma_{k+1}}$. This is \eqref{eq:p2} for $k+1$. For \eqref{eq:p1} we write $(Z_{k+1})_\zeta-E=((Z_k)_\zeta\circ W-E)W_\zeta+(W_\zeta-E)$; with $\alpha:=\exp(\Cs\Sigma_k)-1$ and $\beta:=\Cs\vartheta_{k+1}$ this gives the bound $\alpha(1+\beta)+\beta\le(1+\alpha)e^\beta-1$. Finally, $W(\xi,0)$ and $(\xi,0)$ lie in the convex set $D(\delta_{k+1},s_{k+1})\subseteq D(\delta_k/2,s_k/2)$, on which $\abs{(Z_k)_\zeta}\le\frac32$, so \eqref{eq:Wzero} gives
\[
  \abs{Z_{k+1}(\xi,0)-Z_k(\xi,0)}=\abs{Z_k(W(\xi,0))-Z_k(\xi,0)}\le\tfrac32\Cs\vartheta_{k+1}\delta_{k+1}.\qedhere
\]
\end{proof}

\emph{Relation to \cite{P1}.} Proposition~\ref{prop:iter} corresponds to \cite[Proposition~4.2]{P1}. There, $H_k\circ Z_k$ was a quadratic normal form $a_{k+1}+\langle\omega,\eta\rangle+\frac12\langle\eta,Q_{k+1}(\xi)\eta\rangle$ plus a cubic remainder $R^\ast_k$, and the estimate for $Q_{k+1}-C$ took the place of \eqref{eq:p2}; now $N_k=H_k\circ Z_k$ itself is the normal form. The estimates \eqref{eq:p1} and \eqref{eq:p4} and their proofs are as in \cite{P1}. The last sentence of the proposition, which describes how $Z_{k+1}$ is obtained, is implicit in \cite{P1}.

\section{Proof of Theorem~\ref{thm:main}}\label{sec:proof}

Throughout this section, $\abs h_{\R^{2n}}\le\eA$, and $Z_k$ are the transformations of Proposition~\ref{prop:iter}. We write
\[
  Z_k(\xi,0)=\bigl(X_k(\xi),Y_k(\xi)\bigr),\qquad\Delta_k(\xi):=Z_k(\xi,0)-Z_{k-1}(\xi,0),
\]
with $X_{-1}:=\id$, $Y_{-1}:=0$. By \eqref{eq:p4}, $\abs{\Delta_k}_{\delta_k/2}\le\frac32\Cs\vartheta_k\delta_k$.

\subsection{The parametrization: convergence in \texorpdfstring{$C^1$}{C1}}
This subsection recalls the proof of \cite[Theorem~A]{P1}, with \eqref{eq:normal} in place of \cite[(4.4)]{P1}; it gives the maps $X$, $Y$, $\Phi$, the first statement of (1), and (2) with $\Phi\in C^2$.

By \eqref{eq:p4} and Lemma~\ref{lem:dini}, the maps $Z_k(\cdot,0)$ converge uniformly on $\R^n$ to a continuous map $(X,Y)$. For $\xi\in\R^n$, the ball of radius $\delta_k/2$ around $\xi$ lies in $S(\delta_k/2)$, so Cauchy's estimate gives
\begin{equation}\label{eq:Deltader}
  \abs{(\Delta_k)_\xi}_{\R^n}\le\frac{\frac32\Cs\vartheta_k\delta_k}{\delta_k/2}=3\Cs\vartheta_k .
\end{equation}
By Lemma~\ref{lem:dini} the right hand side is summable. Hence the derivatives converge uniformly on $\R^n$ as well, $X$ and $Y$ are continuously differentiable, $X-\id$ and $Y$ are periodic, and by \eqref{eq:p1}, $\abs{X_\xi-E}\le\frac12$ and $\abs{Y_\xi}\le\frac12$ on $\R^n$. Thus $X-\id$ is Lipschitz continuous with constant $\frac12$, so $X$ is injective; it is surjective, since $\xi\mapsto x-(X(\xi)-\xi)$ is a contraction of $\R^n$ for every $x$; and $X^{-1}$ is $C^1$ by the inverse function theorem. So $X$ is a $C^1$ diffeomorphism of $\R^n$, and $X^{-1}-\id$ is periodic.

\emph{Solutions.} Since $H_k\circ Z_k=N_k$ is a normal form by \eqref{eq:normal}, $(H_k\circ Z_k)_\xi(\xi,0)=0$ and $(H_k\circ Z_k)_\eta(\xi,0)=\omega$. Hence $\zeta(t)=(\xi_0+\omega t,0)$ solves the Hamiltonian system for $H_k\circ Z_k$, and since $Z_k$ is canonical, $z_k(t):=Z_k(\xi_0+\omega t,0)$ solves $\dot z=J\nabla H_k(z)$, that is, $z_k(t)=z_k(0)+\int_0^tJ\nabla H_k(z_k(\sigma))\,d\sigma$. As $k\to\infty$, $z_k\to z:=(X,Y)(\xi_0+\omega\,\cdot)$ uniformly, and $\nabla H_k\to\nabla H$ uniformly on $\R^{2n}$ by Theorem~\ref{thm:approx}. Hence $z(t)=z(0)+\int_0^tJ\nabla H(z(\sigma))\,d\sigma$, so $z$ is a solution of \eqref{eq:hamsys}.

\emph{The torus as a Lagrangian graph.} Let $g:=Y\circ X^{-1}$; it is $C^1$ and periodic. By Lemma~\ref{lem:simple}, $X_{k,\xi}^TY_{k,\xi}$ is symmetric for every $k$, and in the limit $X_\xi^TY_\xi$ is symmetric. Since $g_x\circ X=Y_\xi X_\xi^{-1}$, also $g_x=X_\xi^{-T}(X_\xi^TY_\xi)X_\xi^{-1}$ is symmetric (all evaluated at $X^{-1}(x)$). Hence $g=\nabla\Phi$ for a function $\Phi\in C^2(\R^n)$. Next, $H_k(Z_k(\xi,0))=N_k(\xi,0)$ does not depend on $\xi$, by \eqref{eq:normal}; the left hand side converges to $H(X(\xi),Y(\xi))$, so $H(x,\nabla\Phi(x))$ is constant. The torus $\{(x,\nabla\Phi(x))\}=\{(X(\xi),Y(\xi))\}$ is invariant, and every orbit on it is dense, since the components of $\omega$ are rationally independent by \eqref{eq:dioph}.

\subsection{The parametrization: modulus of continuity}
We first compare sums over the scales $\delta_k$ with the integrals in $\Lambda$.

\begin{lemma}\label{lem:sumint}
For $0<d\le\delta_0$,
\[
  \sum_{k\ge0}K(\delta_k)\min\Bigl\{1,\frac d{\delta_k}\Bigr\}\le6\,\Lambda(d).
\]
For $\delta_0<d\le1$, $\Lambda(d)\ge\Lambda_0:=\int_0^{\delta_0}K(t)\,t^{-1}\,dt>0$.
\end{lemma}

\begin{proof}
Let $d\le\delta_0$, and split the sum into the indices with $\delta_k<d$ and those with $\delta_k\ge d$.

If $\delta_k<d$, then $k\ge1$, and since $K$ is increasing,
\[
  K(\delta_k)\log2=K(\delta_k)\int_{\delta_k}^{\delta_{k-1}}\frac{dt}t\le\int_{\delta_k}^{\delta_{k-1}}\frac{K(t)}t\,dt .
\]
These intervals are disjoint and contained in $(0,2d]$, since $\delta_{k-1}=2\delta_k<2d$. Hence the indices with $\delta_k<d$ contribute at most $\frac1{\log2}\int_0^{2d}K(t)\,t^{-1}\,dt$.

If $\delta_k\ge d$, then, again since $K$ is increasing,
\[
  \frac12\,\frac{K(\delta_k)}{\delta_k}=K(\delta_k)\int_{\delta_k}^{2\delta_k}\frac{dt}{t^2}\le\int_{\delta_k}^{2\delta_k}\frac{K(t)}{t^2}\,dt .
\]
These intervals have disjoint interiors and are contained in $[d,1]$, because $2\delta_0=\varrho_0\le1$. Hence the indices with $\delta_k\ge d$ contribute at most $2d\int_d^1K(t)\,t^{-2}\,dt$.

It remains to replace $2d$ by $d$ in the first integral. Since $K(2d)\le2K(d)$,
\[
  \int_d^{2d}\frac{K(t)}t\,dt\le K(2d)\log2\le2\log2\,K(d),
\]
and since $2d\le2\delta_0\le1$ and $K$ is increasing,
\[
  K(d)=2d\,K(d)\int_d^{2d}\frac{dt}{t^2}\le2d\int_d^{2d}\frac{K(t)}{t^2}\,dt\le2d\int_d^1\frac{K(t)}{t^2}\,dt .
\]
Together, the sum is at most $\frac1{\log2}\int_0^d\frac{K(t)}t\,dt+2K(d)+2d\int_d^1\frac{K(t)}{t^2}\,dt\le\frac1{\log2}\int_0^d\frac{K(t)}t\,dt+6d\int_d^1\frac{K(t)}{t^2}\,dt\le6\Lambda(d)$. The second statement is clear, since $\int_0^d\ge\int_0^{\delta_0}$ and $K>0$ on $(0,1]$.
\end{proof}

\begin{proof}[Proof of the estimate for $X$ and $Y$ in (3)]
Put $\mathcal Z:=(X,Y)$. By the previous subsection, $\mathcal Z(\xi)=(\xi,0)+\sum_{k\ge0}\Delta_k(\xi)$, together with the derivatives, uniformly on $\R^n$. Let $\xi,\xi'\in\R^n$ and $d:=\abs{\xi-\xi'}\in(0,1]$.

\emph{One step.} The function $\Delta_k$ is analytic on $S(\delta_k/2)$ and bounded by $\frac32\Cs\vartheta_k\delta_k$ there. Fix $w\in\C^n$ with $\abs w\le1$ and put $F(\xi''):=(\Delta_k)_\xi(\xi'')\,w$. Cauchy's estimate with radius $\delta_k/4$, applied to $\Delta_k$ at points of $S(\delta_k/4)$, gives $\abs F\le6\Cs\vartheta_k$ on $S(\delta_k/4)$. Applied once more, now to $F$ at real points with radius $\delta_k/4$, it gives $\abs{F_\xi}\le24\Cs\vartheta_k/\delta_k$ on $\R^n$. Integrating $F_\xi$ along the real segment from $\xi'$ to $\xi$,
\[
  \abs{F(\xi)-F(\xi')}\le24\Cs\vartheta_k\,\frac d{\delta_k}.
\]
Taking the supremum over $w$ gives the same bound for $\abs{(\Delta_k)_\xi(\xi)-(\Delta_k)_\xi(\xi')}$. On the other hand, \eqref{eq:Deltader} gives the bound $6\Cs\vartheta_k$. Hence
\[
  \abs{(\Delta_k)_\xi(\xi)-(\Delta_k)_\xi(\xi')}\le24\Cs\vartheta_k\min\Bigl\{1,\frac d{\delta_k}\Bigr\}.
\]

\emph{Summation.} Summing over $k$ and using \eqref{eq:thetaK} and Lemma~\ref{lem:sumint}, we get for $d\le\delta_0$
\[
  \abs{\mathcal Z_\xi(\xi)-\mathcal Z_\xi(\xi')}\le24\Cs c_\vartheta\sum_kK(\delta_k)\min\Bigl\{1,\frac d{\delta_k}\Bigr\}\le144\Cs c_\vartheta\,\Lambda(d).
\]
If $\delta_0<d\le1$, we use $\abs{X_\xi-E}\le\frac12$ and $\abs{Y_\xi}\le\frac12$, which give $\abs{\mathcal Z_\xi(\xi)-\mathcal Z_\xi(\xi')}\le1\le\Lambda(d)/\Lambda_0$. Since the norm of the stacked matrix $\mathcal Z_\xi$ is the maximum of the norms of $X_\xi$ and $Y_\xi$, we have $\abs{X_\xi(\xi)-X_\xi(\xi')}+\abs{Y_\xi(\xi)-Y_\xi(\xi')}\le2\abs{\mathcal Z_\xi(\xi)-\mathcal Z_\xi(\xi')}$. In both cases this is bounded by $c_4\Lambda(d)$ with $c_4:=2\max\{144\Cs c_\vartheta,1/\Lambda_0\}$.
\end{proof}

\subsection{The graph}
\begin{proof}[Proof that $\Phi\in C^{n+1}$, and of the estimate for $\Phi$ in (3)]
Let $g=Y\circ X^{-1}=\nabla\Phi$, $g_k:=Y_k\circ X_k^{-1}$ for $k\ge0$, and $g_{-1}:=0$.

\emph{Inverse maps.} For $k\ge0$, \eqref{eq:p1} gives $\abs{X_{k,\xi}-E}\le\frac12$ on $S(\delta_k/2)$. By Lemma~\ref{lem:inverse} with $a=\delta_k/2$ and $b=\delta_{k+1}/64$, the map $X_k$ is a diffeomorphism of $\R^n$, and $X_k^{-1}$ extends to an analytic map from $S(\delta_{k+1}/64)$ into $S(\delta_{k+1}/32)$. By the Neumann series, $\abs{X_{k,\xi}^{-1}}\le2$, hence $\abs{X_{k,\xi}^{-T}}\le2n$ on $S(\delta_k/2)$. For $k=-1$, with $X_{-1}=\id$, these statements hold trivially.

\emph{Convergence of the graphs.} For $x\in\R^n$ and $\xi:=X^{-1}(x)$, the mean value inequality for $X_k^{-1}$, whose derivative is bounded by $2$, gives
\[
  \abs{X_k^{-1}(x)-X^{-1}(x)}=\abs{X_k^{-1}(X(\xi))-X_k^{-1}(X_k(\xi))}\le2\abs{X(\xi)-X_k(\xi)}.
\]
Since $\abs{Y_{k,\xi}}\le\frac12$, we get
\[
  \abs{g_k(x)-g(x)}\le\abs{Y_k(X_k^{-1}(x))-Y_k(\xi)}+\abs{Y_k(\xi)-Y(\xi)}\le\abs{X(\xi)-X_k(\xi)}+\abs{Y_k(\xi)-Y(\xi)},
\]
so $g_k\to g$ uniformly on $\R^n$.

\emph{The increments.} Let $k\ge-1$, and let $W=(u,w)$ be the transformation of Theorem~\ref{thm:analytic} with $r=\delta_{k+1}$, $s=s_{k+1}$, $\vartheta=\vartheta_{k+1}$, $N$ and $R$ as in the last sentence of Proposition~\ref{prop:iter}, so that $Z_{k+1}=Z_k\circ W$ by Proposition~\ref{prop:iter} (with $Z_{-1}=\id$). Put $v:=w(\cdot,0)$. By \eqref{eq:Zaffine},
\[
  Z_{k+1}(\xi,0)=Z_k(u(\xi),v(\xi))=\bigl(X_k(u(\xi)),\,Y_k(u(\xi))+X_{k,\xi}(u(\xi))^{-T}v(\xi)\bigr),
\]
that is,
\[
  X_{k+1}=X_k\circ u,\qquad Y_{k+1}=Y_k\circ u+(X_{k,\xi}^{-T}\circ u)\,v .
\]
On $\R^n$ we have $X_{k+1}^{-1}=u^{-1}\circ X_k^{-1}$, and therefore
\begin{equation}\label{eq:graphinc}
  G_{k+1}:=g_{k+1}-g_k=Y_{k+1}\circ u^{-1}\circ X_k^{-1}-Y_k\circ X_k^{-1}=\bigl(X_{k,\xi}^{-T}\,(v\circ u^{-1})\bigr)\circ X_k^{-1}.
\end{equation}
As in Section~\ref{sec:analytic}, the reparametrization $u$ has disappeared; only $v$ remains. By \eqref{eq:Wder} and \eqref{eq:thetasum}, $\abs{u_\xi-E}\le\Cs\vartheta_{k+1}\le\log\frac32<\frac12$ on $S(\delta_{k+1}/2)$. By Lemma~\ref{lem:inverse} with $a=\delta_{k+1}/2$ and $b=\delta_{k+1}/32$, $u^{-1}$ extends to an analytic map from $S(\delta_{k+1}/32)$ into $S(\delta_{k+1}/16)$, where $\abs v\le\Cs\vartheta_{k+1}s_{k+1}$ by \eqref{eq:wsmall}. Consequently the right hand side of \eqref{eq:graphinc} is defined and analytic on $S(\delta_{k+1}/64)$: there $X_k^{-1}$ takes values in $S(\delta_{k+1}/32)\subseteq S(\delta_k/2)$, where $\abs{X_{k,\xi}^{-T}}\le2n$. So it is an analytic extension of $G_{k+1}$, and, with $s_k=\delta_k^n$,
\begin{equation}\label{eq:Gk}
  \abs{G_k}_{\delta_k/64}\le2n\Cs\vartheta_k\,\delta_k^{\,n}\qquad(k\ge0).
\end{equation}

\emph{Derivatives up to order $n$.} Let $x\in\R^n$ and let $\beta$ be a multi-index. The polydisc of radius $\delta_k/64$ around $x$ lies in $S(\delta_k/64)$, so Lemma~\ref{lem:cauchy}(3) and \eqref{eq:Gk} give
\begin{equation}\label{eq:Gkder}
  \abs{\partial^\beta G_k(x)}\le\beta!\,2n\Cs\vartheta_k\,\delta_k^{\,n}\Bigl(\frac{64}{\delta_k}\Bigr)^{\abs\beta}.
\end{equation}
For $\abs\beta\le n$ this is at most $c_2\vartheta_k$ with $c_2:=2n\,n!\,64^n\Cs$, since $\delta_k\le1$ and $\beta!\le\abs\beta!\le n!$. Since $\sum_k\vartheta_k<\infty$, the series $g=\sum_{k\ge0}G_k$ converges on $\R^n$ together with all derivatives of order at most $n$, uniformly. Hence $g\in C^n$, and since $g=\nabla\Phi$, $\Phi\in C^{n+1}$. The torus is the graph of $g$, hence a submanifold of class $C^n$, and it is Lagrangian because $g$ is a gradient. This completes the proof of (2).

\emph{Modulus of continuity.} For $\abs\beta=n+1$, \eqref{eq:Gkder} is at most $64(n+1)c_2\vartheta_k/\delta_k$. Let $\abs\alpha=n$, $x,x'\in\R^n$ and $d:=\abs{x-x'}\in(0,1]$. By the mean value inequality, applied to $\partial^\alpha G_k$ along the segment from $x'$ to $x$,
\[
  \abs{\partial^\alpha G_k(x)-\partial^\alpha G_k(x')}\le\sum_{i=1}^n\sup_{\R^n}\abs{\partial_i\partial^\alpha G_k}\,\abs{x_i-x'_i}\le64n(n+1)c_2\vartheta_k\,\frac d{\delta_k},
\]
and trivially this difference is at most $2c_2\vartheta_k$. So it is bounded by $64n(n+1)c_2\vartheta_k\min\{1,d/\delta_k\}$. Summing over $k$, \eqref{eq:thetaK} and Lemma~\ref{lem:sumint} give for $d\le\delta_0$
\[
  \abs{\partial^\alpha g(x)-\partial^\alpha g(x')}\le c_3\Lambda(d),\qquad c_3:=384n(n+1)c_2c_\vartheta.
\]
For $\delta_0<d\le1$ the difference is at most $2c_2\sum_k\vartheta_k\le2c_2\Theta\le2c_2\Theta\,\Lambda(d)/\Lambda_0$. Since $g=\nabla\Phi$, the derivatives $\partial^\alpha g$ with $\abs\alpha=n$ are exactly the derivatives of order $n+1$ of $\Phi$. Hence (3) holds with $c:=\max\{c_4,c_3,2c_2\Theta/\Lambda_0\}$.
\end{proof}

\subsection{Smoothness along the orbits}
\begin{proof}[Proof of the second statement of (1)]
Since $h\in C^{2n}$ and the other terms of $H$ are polynomials, $\nabla H$ is of class $C^{2n-1}$. Define $P_1:=J\nabla H$ and, recursively, $P_{j+1}:=(P_j)_z\,P_1$ for $j\ge1$. Then $P_j$ is of class $C^{2n-j}$ for $1\le j\le2n$, in particular continuous. Let $z(t)=(X,Y)(\xi_0+\omega t)$. By (1), $z$ is a solution of $\dot z=P_1(z)$, and by induction $z$ is $j$ times continuously differentiable with $z^{(j)}(t)=P_j(z(t))$, for $j\le2n$: if this holds for some $j<2n$, then $P_j\in C^1$ and the chain rule gives $z^{(j+1)}=(P_j)_z(z)\,\dot z=P_{j+1}(z)$. Hence $t\mapsto z(t)$ is of class $C^{2n}$. Applying this with $\xi_0=\xi$, we get $\partial_\omega^j(X,Y)(\xi)=z^{(j)}(0)=P_j\bigl(X(\xi),Y(\xi)\bigr)$, which is a continuous function of $\xi\in\R^n$. Since $z^{(j)}(t)=\partial_\omega^j(X,Y)(\xi+\omega t)$, these directional derivatives can also be iterated: $\partial_\omega^{j}$ is the $j$-fold application of the derivative along $\omega$.
\end{proof}

\section{Can the parametrization be more regular?}\label{sec:balance}

Since we deal with a single, fixed torus, one might hope to obtain more regularity of the parametrization $X$, somehow from the regularity of the graph. In this section we explain why we can't get beyond $C^1$. The discussion is heuristic in one point, which we indicate.

\emph{The vector field on the torus.} Let $g=\nabla\Phi$. By Theorem~\ref{thm:main}(1), the $x$-component $x(t)=X(\xi_0+\omega t)$ of a solution on the torus satisfies $\dot x=H_y(x,g(x))$. So the flow on the torus, written in the angular variables, is the flow of the vector field
\[
  F(x):=H_y\bigl(x,g(x)\bigr)=\omega+Cg(x)+h_y\bigl(x,g(x)\bigr)
\]
on $\R^n/2\pi\Z^n$. Since $h_y\in C^{2n-1}$ and $g\in C^n$, we have $F\in C^n$. Its derivatives of order $n$ have the modulus of continuity $c'\Lambda$, where $c'$ depends on $n$, $\gamma$, $C$, $K$ and bounds for the derivatives of $h$ of order at most $n+1$: by the chain rule, the only term in $\partial^\alpha F$, $\abs\alpha=n$, which is not Lipschitz continuous is $\bigl(C+h_{yy}(x,g(x))\bigr)\partial^\alpha g(x)$, whose modulus is controlled by Theorem~\ref{thm:main}(3); and Lipschitz terms are dominated by $\Lambda$, since $K(t)\ge t$ gives $\Lambda(d)\ge d$. Differentiating $X(\xi_0+\omega t)=x(t)$ with respect to $t$ gives
\begin{equation}\label{eq:conj}
  X_\xi\,\omega=F\circ X .
\end{equation}
So $X$ conjugates the linear flow with frequency $\omega$ to the flow of $F$. This conjugacy is unique up to a translation: if $\tilde X$ is another homeomorphism of $\R^n$ with $\tilde X-\id$ periodic and $\tilde X(\xi+\omega t)=\phi_F^t(\tilde X(\xi))$, where $\phi_F^t$ is the flow of $F$, then $\psi:=X^{-1}\circ\tilde X$ satisfies $\psi(\xi+\omega t)=\psi(\xi)+\omega t$, so $\psi-\id$ is constant on the orbits of the linear flow; these are dense, so $\psi-\id$ is constant. Hence the regularity of $X$ is determined by $F$, and the question is how regular the linearizing conjugacy of a vector field of class $C^n$ is. This is the problem of \cite{Albrecht05F,Paulusch26}, now read in the opposite direction.

\emph{The balance of derivatives.} Write $X=\id+V$. Then \eqref{eq:conj} becomes
\[
  \partial_\omega V=F\circ(\id+V)-\omega .
\]
If $V$ is of class $C^s$ with $s\le n$, the right hand side is of class $C^s$ as well, and not better, in general. The linear equation $\partial_\omega V=f$ loses $\tau$ derivatives: in the Sobolev scale, $f\in H^\sigma$ gives $V\in H^{\sigma-\tau}$ by \eqref{eq:dioph}, and for $\tau=n-1$ this loss is sharp, as one sees by taking $f=e^{i\langle k,x\rangle}$ along the infinitely many $k$ with $\abs{\langle k,\omega\rangle}\le c(n)\abs\omega\abs k^{1-n}$ provided by Dirichlet's theorem. Since $F$ is only of class $C^n$, the right hand side cannot be expected to be better than $C^n$, however regular $V$ is, and so $V$ cannot be expected to be better than
\[
  C^{n-\tau}=C^1 .
\]
In other words, the $n$ derivatives of the graph are almost completely used up by the small divisors, and $C^1$ is what remains for the parametrization. This is the point where the argument is heuristic: we have not shown that for every $\omega$ there are Hamiltonians for which $X$ is not of class $C^{1+\varepsilon}$. The bookkeeping is, however, exactly the relation between the parametrization $u\in C^s$ and the graph $v\circ u^{-1}\in C^{s+\tau}$ in \cite[Theorem~2]{Salamon04}, which corresponds to $s=1$ in our situation. A more regular parametrization would require a more regular graph, and the regularity of the graph is limited by the $2n$ derivatives of $h$: the construction loses $\tau+1=n$ of them for the graph and $2\tau+1=2n-1$ for the parametrization.


\emph{What remains.} The only additional smoothness of the parametrization that we can establish is the one along the orbits: by Theorem~\ref{thm:main}(1), $(X,Y)$ is of class $C^{2n}$ in the direction of $\omega$. This is not a property of small divisors at all, but of the differential equation \eqref{eq:hamsys}, whose right hand side is of class $C^{2n-1}$.

\begin{remark}
As in \cite[Remark~4.3]{P1}, the proof works for an integer $\tau\ge n-1$, if $h$ is of class $C^{2\tau+2}$ and the pure derivatives of order $2\tau+2$ satisfy the Dini condition. One takes $s_k=\delta_k^{\tau+1}$ with $\delta_k=2^{-k}\delta_0$ as before, and applies Theorem~\ref{thm:approx} with $m=2\tau+2$. Then the graph of the torus is of class $C^{\tau+1}$, its derivatives of order $\tau+1$ have the modulus of continuity $c\Lambda$, and the parametrization is of class $C^1$ and of class $C^{2\tau+2}$ along the orbits.
\end{remark}

\subsection*{Acknowledgements}
The author thanks Jonas Mahnkopp for the suggestion to keep the terms of higher order in the action variables in the normal form, which simplified the iteration in Section~\ref{sec:iteration} considerably.

This paper was written in collaboration with the AI system Claude (Anthropic; model Claude Opus 5.5). The observation that the graph estimate yields a torus of class $C^n$, the estimates of Sections~\ref{sec:analytic}--\ref{sec:proof}, and the discussion in Section~\ref{sec:balance} were worked out jointly in this collaboration; the proofs were checked independently by a second instance of the system. The author has verified all arguments and references and takes full responsibility for the content. Any remaining errors are the author's own.


\begin{thebibliography}{99}\small
\bibitem{AlbrechtDiss} J. Albrecht, \emph{\"Uber die Stabilit\"at invarianter Tori in Hamiltonschen Systemen, die bis auf eine endlich oft differenzierbare St\"orung analytisch und integrabel sind}, Dissertation, Johannes Gutenberg-Universit\"at Mainz, 2005, doi:10.25358/openscience-1904.
\bibitem{Albrecht05F} J. Albrecht, Kleine Nenner bei $2\pi$-periodischen Vektorfeldern, in: H.\,P. Delfosse, H.\,R. Yousefi (eds.), \emph{Festschrift f\"ur Michael Albrecht zum 65. Geburtstag}, Traugott Bautz, Nordhausen, 2005, 371--388.
\bibitem{Albrecht07a} J. Albrecht, An analytic KAM-theorem, preprint, 2007, arXiv:0705.0275.
\bibitem{Albrecht07} J. Albrecht, On the existence of invariant tori in nearly-integrable Hamiltonian systems with finitely differentiable perturbations, \emph{Regul. Chaotic Dyn.} \textbf{12} (2007), 281--320.
\bibitem{Bounemoura20} A. Bounemoura, Positive measure of KAM tori for finitely differentiable Hamiltonians, \emph{J. \'Ec. polytech. Math.} \textbf{7} (2020), 1113--1132.
\bibitem{ChengWang13} C.-Q. Cheng, L. Wang, Destruction of Lagrangian torus for positive definite Hamiltonian systems, \emph{Geom. Funct. Anal.} \textbf{23} (2013), 848--866.
\bibitem{Moser70} J. Moser, On the construction of almost periodic solutions for ordinary differential equations, in: \emph{Proc. Internat. Conf. on Functional Analysis and Related Topics (Tokyo, 1969)}, Univ. of Tokyo Press, Tokyo, 1970, 60--67.
\bibitem{P1} J. Paulusch, Differentiable invariant tori in nearly integrable Hamiltonian systems with $C^{2n}$ perturbations satisfying a Dini condition, preprint, 2026, arXiv:2611.37156.
\bibitem{Paulusch26} J. Paulusch, Linearization of vector fields on the $n$-torus of class $C^n$ with Dini continuous highest derivatives, preprint, 2026, arXiv:2611.36224.
\bibitem{Poschel80} J. P\"oschel, \"Uber invariante Tori in differenzierbaren Hamiltonschen Systemen, \emph{Bonner Math. Schriften} \textbf{120} (1980).
\bibitem{Russmann75} H. R\"ussmann, On optimal estimates for the solutions of linear partial differential equations of first order with constant coefficients on the torus, in: J. Moser (ed.), \emph{Dynamical systems, theory and applications}, Lecture Notes in Physics \textbf{38}, Springer, Berlin, 1975, 598--624.
\bibitem{Salamon04} D.\,A. Salamon, The Kolmogorov--Arnold--Moser theorem, \emph{Math. Phys. Electron. J.} \textbf{10} (2004), Paper 3.
\bibitem{TongLi25} Z. Tong, Y. Li, Towards continuity: universal frequency-preserving KAM persistence and remaining regularity in nearly non-integrable Hamiltonian systems, \emph{Commun. Contemp. Math.} \textbf{27} (2025), doi:10.1142/S021919972450038X.
\end{thebibliography}
\end{document}